\documentclass[11pt,letterpaper]{article}
\usepackage[T1]{fontenc}
\usepackage{lmodern}
\usepackage[hmargin=24mm,vmargin=23mm]{geometry}
\usepackage{amsmath,amssymb,amsthm,booktabs}
\usepackage{microtype}
\usepackage{xcolor}
\usepackage{tikz}
\tikzset{tree drawing/.style={line width=.53pt,line cap=round,
    every node/.style={font=\small,inner sep=2pt}},
    inner vertex/.style={circle,fill=black,inner sep=0pt,minimum size=4.4pt},
    leaf/.style={circle,draw=black,fill=white,inner sep=0pt,minimum size=4.8pt}}
\definecolor{refblue}{RGB}{24,62,137}
\definecolor{refred}{RGB}{153,42,38}
\usepackage[colorlinks=true,linkcolor=refblue,citecolor=refred,urlcolor=refblue]{hyperref}
\hypersetup{pdftitle={Maximizing the First Positive Steklov Eigenvalue of Trees with a Fixed Number of Leaves and Bounded Degree},pdfauthor={Jing Huang and Shuchao Li},pdfsubject={Lin and Zhao's Problem 3.4, revised abstract and introduction}}
\newtheorem{theorem}{Theorem}[section]
\newtheorem{lemma}[theorem]{Lemma}
\newtheorem{proposition}[theorem]{Proposition}
\newtheorem{corollary}[theorem]{Corollary}
\newtheorem{problem}[theorem]{Problem}
\newtheorem{conjecture}[theorem]{Conjecture}
\theoremstyle{definition}
\newtheorem{definition}[theorem]{Definition}
\newcommand{\R}{\mathbb R}
\newcommand{\T}{\mathcal T}
\newcommand{\one}{\mathbf 1}
\newcommand{\B}{B_b}
\newcommand{\E}{E_b}
\newcommand{\Ts}{T^*(\ell,D)}
\newcommand{\ceil}[1]{\lceil #1\rceil}
\newcommand{\floor}[1]{\lfloor #1\rfloor}
\newcommand{\norm}[1]{\lVert #1\rVert_2}
\newcommand{\arxiv}[1]{\href{https://arxiv.org/abs/#1}{\mbox{arXiv:#1}}}
\begin{document}
\begin{center}
{\LARGE Maximizing the First Positive Steklov Eigenvalue
of Trees with a Fixed Number of Leaves and Bounded Degree\par}
\vspace{11pt}
\begingroup
\renewcommand{\thefootnote}{\fnsymbol{footnote}}
{\large
Jing Huang\footnote{E-mail addresses:
\href{mailto:jhuangmath@gzhu.edu.cn}{\texttt{jhuangmath@gzhu.edu.cn}} (J.~Huang),
\href{mailto:lscmath@ccnu.edu.cn}{\texttt{lscmath@ccnu.edu.cn}} (S.~Li).}\textsuperscript{,1}
and Shuchao Li\footnote{Corresponding author.}\textsuperscript{,2,3}\par}
\endgroup
\vspace{7pt}
{\small
\textsuperscript{1}School of Mathematics and Information Science, Guangzhou University,\\
Guangzhou 510006, China\\[3pt]
\textsuperscript{2}School of Mathematics and Statistics, and Hubei Key Lab--Math. Sci.,\\
Central China Normal University, Wuhan 430079, China\\[3pt]
\textsuperscript{3}Key Laboratory of Nonlinear Analysis \& Applications (Ministry of Education),\\
Central China Normal University, Wuhan 430079, China\par}
\end{center}
\medskip
\begin{abstract}
Let $T$ be a finite tree whose boundary is the set of leaves,
and let $\lambda_2(T)$ be its first positive Steklov eigenvalue.
For integers $\ell,D\ge3$, let $\T(\ell,D)$ be the family of
trees with $\ell$ leaves and maximum degree at most $D$.
Lin and Zhao asked which trees in $\T(\ell,D)$ maximize
$\lambda_2$. Their balanced tree $\Ts$ is obtained by dividing
the $\ell$ leaves into $\min\{\ell,D\}$ groups at the root
and recursively dividing each group of $s>1$ leaves into
$\min\{s,D-1\}$ subgroups, always as evenly as possible.
They conjectured that for each fixed $D$, $\Ts$ is extremal
for all sufficiently large $\ell$. We determine the maximum $\lambda(\ell,D)$ for all $\ell,D\ge3$
and prove that $\Ts$ is extremal except
for $(\ell,D)=(6,4),(7,5),(8,3),(8,6)$ and $(14,3)$.
The maximizer is unique if and only if $\ell\le D$,
$\ell\equiv0,1\pmod D$, or $(\ell,D)$ is one of these five
pairs. In all other cases, we give a finite recursive
construction that produces every extremal tree exactly
once up to isomorphism. We also prove that
$
\left|\lambda(\ell,D)-\frac{D(D-2)}{(D-1)\ell}\right|
<(7-2\sqrt6)\frac{D^2}{\ell^2}.$
The constant is optimal even as $\ell/D\to\infty$,
and the order $\ell^{-2}$ is sharp for each fixed $D$.
\end{abstract}
\setlength{\abovedisplayskip}{9pt plus 2pt minus 3pt}
\setlength{\belowdisplayskip}{9pt plus 2pt minus 3pt}
\medskip
\noindent\textbf{Keywords.} Steklov eigenvalue, Dirichlet-to-Neumann map,
tree, leaf boundary, maximum degree

\smallskip
\noindent\textbf{Mathematics Subject Classification (2020).} 05C50, 05C05, 35R02

\section{Introduction}

The Steklov eigenvalues of a domain are those of its
Dirichlet-to-Neumann map, which sends a boundary function
to the outward normal derivative of its harmonic
extension~\cite{CGGS,Stekloff}. Weinstock~\cite{Weinstock}
proved that among bounded simply connected plane domains
with smooth boundary of a given length, the disk uniquely
maximizes the first positive Steklov eigenvalue.

Let $T$ be a finite tree with $\ell\ge2$ leaves.
We take the leaves as the boundary $\partial T$, so $\ell$
plays the role of the perimeter. We call the remaining
vertices \emph{interior vertices}. Each function
$\varphi\colon\partial T\to\R$ has a unique \emph{harmonic
extension} $\widehat\varphi$ to $V(T)$. At each interior
vertex $x$, $\widehat\varphi(x)$ is the average of
$\widehat\varphi(y)$ over the neighbours $y\sim x$.
The \emph{Dirichlet-to-Neumann map}
$\Lambda_T\colon\R^{\partial T}\to\R^{\partial T}$ is given by
\[
 (\Lambda_T\varphi)(x)=\varphi(x)-\widehat\varphi(y),
 \qquad x\in\partial T,
\]
where $y$ is the unique neighbour of $x$. The eigenvalues
of $\Lambda_T$ are the \emph{Steklov eigenvalues} of
$T$~\cite{CGR,HHW}.
Since $\Lambda_T$ is symmetric and positive semidefinite
with kernel consisting of the constant functions, its
second smallest eigenvalue $\lambda_2(T)$ is the first
positive one.

A tree with two leaves is a path. Since harmonic functions
on a path are linear, a path of length $r$ has
$\lambda_2=2/r$. Thus $K_2$ is the unique maximizer
in this case. For $\ell\ge3$, the star $K_{1,\ell}$ has
$\lambda_2=1$, whereas every other tree with $\ell$
leaves has diameter at least three and hence
$\lambda_2\le2/3$ by He and Hua~\cite[Theorem~1.3]{HH}.
Lin and Zhao asked how a bound on the maximum degree
affects this problem.

\begin{problem}[{\cite[Problem~3.4]{LZ}}]\label{prob:LZ}
	For integers $\ell,D\ge3$, let $\T(\ell,D)$ be the family
	of trees with $\ell$ leaves and maximum degree at most $D$.
	Determine all trees in $\T(\ell,D)$ that maximize $\lambda_2$.
\end{problem}

Write $\lambda(\ell,D)=\max_{T\in\T(\ell,D)}\lambda_2(T)$.
We call the maximizers \emph{extremal trees} and count them
up to isomorphism as unrooted trees. The star settles the
case $\ell\le D$. The order of a tree in $\T(\ell,D)$ is
unbounded, since we may subdivide an edge arbitrarily many
times. For related problems on trees of fixed order, see
\cite{LZorder} for a prescribed number of leaves and
\cite{ALS,LZorder} for a prescribed diameter.

Lin and Zhao~\cite{LZ} posed Problem~\ref{prob:LZ} in their
work on planar graphs. They proved that $\lambda_2\le8D/\ell$
for a connected planar graph of maximum degree at most $D$
with its $\ell$ leaves as boundary. For bounds involving
genus or crossing number, see~\cite{CSZ,LLYZ}.
For trees, He and Hua~\cite[Theorem~1.1]{HH} obtained
$\lambda(\ell,D)\le4(D-1)/\ell$, and Ai, Ji, Lian and
Yang~\cite[Theorem~1.4]{AJLY} improved it to $D/\ell$.

Wang and Wang~\cite[Theorem~1.1]{WW} proved that
$\lambda_2(T)\le\frac{D(D-2)}{(D-1)\ell-D}$ for $T\in\T(\ell,D)$,
with equality precisely for balls of positive integer radius
in the infinite $D$-regular tree. When such a ball is rooted
at its centre, the leaves below each interior vertex are
divided equally among its children. For general $\ell$,
Lin and Zhao proposed dividing them as evenly as possible,
using one coin for each leaf.

\begin{definition}[Lin and Zhao~{\cite[Definition~3.5]{LZ}}]
	\label{def:balanced}
	Construct the \emph{balanced tree} $\Ts$ as follows.
	The numbers of coins given to any two children of the
	same vertex must differ by at most one.
	\begin{enumerate}
		\setlength{\itemsep}{2pt}
		\setlength{\parskip}{0pt}
		\setlength{\parsep}{0pt}
		\item Start with a root carrying $\ell$ coins.
		\item Give the root $\min\{\ell,D\}$ children and distribute
		the $\ell$ coins among them.
		\item At each nonroot vertex with $s>1$ coins, distribute
		them among $\min\{s,D-1\}$ new children.
		\item Repeat Step~3 until no vertex has more than one coin.
	\end{enumerate}
\end{definition}

The construction determines $\Ts\in\T(\ell,D)$ up to
isomorphism. For $\ell=D(D-1)^{h-1}$ with $h\ge1$, $\Ts$
is the ball of radius $h$ and hence the unique extremal tree.

\begin{conjecture}[Lin and Zhao~{\cite[Conjecture~3.6]{LZ}}]
	\label{conj:LZ}
	For each fixed $D\ge3$, the balanced tree $\Ts$ is
	extremal for all sufficiently large $\ell$.
\end{conjecture}

Computations by Ai, Ji, Lian and Yang~\cite[Tables~2 and~3]{AJLY}
suggested that $\Ts$ is not extremal for $(\ell,D)=(6,4)$
and $(8,3)$. We prove that there are only three further
exceptions and solve Problem~\ref{prob:LZ} for all $\ell,D\ge3$.

For positive integers $p,q$, let $S(p,q)$ be the
\emph{double star} obtained by attaching $p$ leaves to one
end of an edge and $q$ to the other. An edge gives the
\emph{split} $p+q$ if deleting it separates the leaves
of the tree into sets of sizes $p$ and $q$.

In $T^*(6,4)$ the four children of the root receive $2,2,1,1$
coins. The edge to either child with two coins gives the
split $2+4$, whereas the central edge of $S(3,3)$ gives
$3+3$. In each tree the leaves on either side of the chosen
edge are distributed as evenly as possible, yet
\[
 \lambda_2(T^*(6,4))=\frac13<\frac25=\lambda_2(S(3,3)).
\]

For a general split $p+q$ with $p,q\ge2$, place $p$ coins
at one end of an edge and $q$ at the other. Each end
already has a neighbour and can have at most $b=D-1$
children. Apply Steps~3 and~4 of Definition~\ref{def:balanced}
at both ends and denote the resulting tree by $\E(p,q)$.
If $p,q\le b$, then $\E(p,q)=S(p,q)$.

Put $m=\ceil{\ell/D}$ and suppose $\ell>D$.
Every $T\in\T(\ell,D)$ has an interior vertex $v$ such that
each component of $T-v$ contains at most half the leaves
of $T$. Since there are at most $D$ components, one of them
contains at least $m$ leaves. The edge joining it to $v$
gives a split $p+q$ with $m\le p\le q$. For any such split,
Proposition~\ref{prop:edge} gives
$\lambda_2(T)\le\lambda_2(\E(p,q))$. Hence
\[
 \lambda(\ell,D)=
 \max_{m\le p\le\floor{\ell/2}}\lambda_2(\E(p,\ell-p)).
\]
Choose a child of the root of $\Ts$ that receives $m$ coins.
The remaining $\ell-m$ coins are divided as evenly as possible
among the other $b$ children, so $\Ts=\E(m,\ell-m)$.
Only the term with $p=m+1$ can exceed the value at $p=m$.

\begin{theorem}\label{thm:main}
	For all integers $\ell,D\ge3$, the balanced tree $\Ts$
	is extremal except when $
	(\ell,D)\in\{(6,4),(7,5),(8,3),(8,6),(14,3)\}.$
	In each exceptional case, $\E(m+1,\ell-m-1)$ is the
	unique extremal tree.
\end{theorem}

In particular, $\ell\ge15$ suffices in Conjecture~\ref{conj:LZ}
for every $D\ge3$, and $(14,3)$ shows that this bound is sharp.

To determine all extremal trees, we examine the branches
at an interior vertex $v$ of $T$. A \emph{branch} $R$
at $v$ consists of a component of $T-v$ and the edge $vw$
joining it to $v$. We call $w$ its \emph{root} and $v$ its
\emph{attachment vertex}. We do not count $v$ as a leaf.
The \emph{ancestral matrix} $\Gamma_R$~\cite{ADW} is indexed
by the leaves of $R$. Its $(x,y)$-entry is the number of
edges common to the paths from $v$ to $x$ and $y$, including
$vw$. Write $\rho(R)$ for its largest eigenvalue.
The \emph{balanced branch} $\B(n)$ is obtained by placing
$n\ge1$ coins at $w$ and applying Steps~3 and~4 of
Definition~\ref{def:balanced}. Write $\rho_n=\rho(\B(n))$.

For $(\ell,D)=(8,5)$, both $T^*(8,5)$ and $S(4,4)$ attain
the maximum $1/3$, with splits $2+6$ and $4+4$, respectively.
At the root of $T^*(8,5)$ there are three copies of $\B(2)$
and two pendant edges. The ancestral matrix of $\B(2)$ is
$\left(\begin{smallmatrix}2&1\\1&2\end{smallmatrix}\right)$,
so $\rho_2=3$. Subdividing either pendant edge once raises
the spectral radius of that branch from $1$ to $2$.
The two largest branch spectral radii are still $3$, so
$\lambda_2$ remains $1/3$ by Lemma~\ref{lem:two}.
This gives a third extremal tree with the same split $2+6$
as $T^*(8,5)$.

\begin{theorem}\label{thm:all}
	The maximizer in $\T(\ell,D)$ is unique if and only if
	$\ell\le D$, $\ell\equiv0,1\pmod D$, or $(\ell,D)$ is
	one of the five exceptions in Theorem~\ref{thm:main}.
	In all other cases, $\lambda(\ell,D)=1/\rho_m$, and the
	extremal trees are precisely those with an interior vertex
	$v$ such that $\rho(R)\le\rho_m$ for every branch $R$ at
	$v$, together with $S(4,4)$ for $(\ell,D)=(8,5)$ and
	$S(3,6)$ for $(\ell,D)=(9,7)$.
\end{theorem}

Proposition~\ref{prop:asymptotic} gives a uniform estimate
for the maximum. For all $\ell,D\ge3$,
\[
 \left|\lambda(\ell,D)-\frac{D(D-2)}{(D-1)\ell}\right|
 <(7-2\sqrt6)\frac{D^2}{\ell^2}.
\]
The constant $7-2\sqrt6$ cannot be reduced even when
$\ell/D\to\infty$. For fixed $D$, the balls attaining
the bound of Wang and Wang show that the order $\ell^{-2}$
is best possible.

In Section~\ref{sec:cuts} we use a variational formula for
$1/\lambda_2$ and discrete convexity to compare branches with
the same number of leaves. In Section~\ref{sec:edge} we
maximize $\lambda_2$ for each split with $m\le p\le q$ and
compare the resulting maxima. In Section~\ref{sec:all} we
prove both theorems and the estimate above, then give a
recursive construction of all extremal trees when the
maximizer is not unique (Definition~\ref{def:construct}
and Proposition~\ref{prop:construct}).

\section{A variational formula and balanced branches}\label{sec:cuts}
Choose a root of $T$. For $g\in\R^{\partial T}$ and $e\in E(T)$,
let $g_e$ be the sum of $g$ over the leaves of $T$ in the
component of $T-e$ that does not contain the root. Put
\[
 Q_T(g)=\sum_{e\in E(T)}g_e^2.
\]
Let $\one$ denote the all-ones vector. If $g\in\one^\perp$,
the sums on the two sides of each edge are negatives of each
other, so $Q_T(g)$ is independent of the root.

The following formula is due to
Ai, Lin and Shi~\cite[Propositions~3.1 and~3.2]{ALS}.
See also Wang and Wang~\cite[Proposition~2.1]{WW}.

\begin{lemma}\label{lem:cut}
For a tree $T$ with at least two leaves,
\begin{equation}\label{eq:cut}
 \mu(T):=\frac1{\lambda_2(T)}
 =\max_{0\ne g\in\one^\perp}\frac{Q_T(g)}{\norm{g}^2}.
\end{equation}
The maximizers are precisely the eigenvectors of $\Lambda_T$
for $\lambda_2(T)$.
\end{lemma}
\begin{proof}
Since $\Lambda_T$ is symmetric with kernel spanned by
$\one$~\cite[Section~2]{HH}, its restriction to $\one^\perp$
is invertible. Denote the inverse by $\Lambda_T^{-1}$.
For $g\in\one^\perp$, put $\varphi=\Lambda_T^{-1}g$.
Its harmonic extension satisfies
\[
 \sum_{y\sim x}\bigl(\widehat\varphi(x)-\widehat\varphi(y)\bigr)
 =\begin{cases}
    g(x) & x\in\partial T,\\
    0 & x\notin\partial T.
  \end{cases}
\]
Let $e=xy$, with $y$ farther from the root than $x$.
Sum these equations over the component of $T-e$ containing
$y$. The two terms from each edge inside the component
cancel, leaving $g_e=\widehat\varphi(y)-\widehat\varphi(x)$.

Multiplying the equation at $x$ by $\widehat\varphi(x)$,
summing over all vertices and combining the two terms
from each edge, we obtain
\[
 \begin{aligned}
 g^\top\Lambda_T^{-1}g
 &=\sum_{x\in\partial T}\varphi(x)g(x)=\sum_{x\in V(T)}\sum_{y\sim x}
   \widehat\varphi(x)
   \bigl(\widehat\varphi(x)-\widehat\varphi(y)\bigr)\\
 &=\sum_{xy\in E(T)}
   \bigl(\widehat\varphi(x)-\widehat\varphi(y)\bigr)^2
   =Q_T(g).
 \end{aligned}
\]
By the Rayleigh principle, the maximum in \eqref{eq:cut}
is the largest eigenvalue of $\Lambda_T^{-1}$ on $\one^\perp$,
namely $1/\lambda_2(T)$. The corresponding eigenvectors are
precisely those of $\Lambda_T$ for $\lambda_2(T)$.
\end{proof}

We now write $Q_T(g)$ as a sum over the branches at an
interior vertex. For a branch $R$ with attachment vertex $v$,
write $\partial R$ for its leaf set and call the edge incident
with $v$ its \emph{first edge}. Isomorphisms of branches
preserve the attachment vertex.

For $g\in\R^{\partial R}$, let $g_e$ be the sum of $g$ over
the leaves in the component of $R-e$ not containing $v$.
On the first edge, $g_e=\one^\top g$. We do not require
this sum to be zero on a single branch.
Expanding the squares gives
\[
 Q_R(g):=\sum_{e\in E(R)}g_e^2
 =\sum_{x,y\in\partial R}(\Gamma_R)_{xy}g(x)g(y)
 =g^\top\Gamma_Rg.
\]
Indeed, for each ordered pair $(x,y)$, the term $g(x)g(y)$
occurs once for each edge common to the paths from $v$ to
$x$ and $y$. The edges incident with the leaves in $\partial R$
contribute $\norm{g}^2$, so $\Gamma_R$ is positive definite.
All its entries are positive since every path from $v$ to
a leaf contains the first edge. By the Perron--Frobenius
theorem, $\rho(R)$ is simple and has a positive eigenvector.

Let $R_1,\ldots,R_k$ be the branches at an interior vertex
$v$ of $T$. For $g\in\one^\perp$, let $g_i$ be its restriction
to $\partial R_i$. Rooting $T$ at $v$ and grouping the edges
by branch gives
\[
 Q_T(g)=\sum_{i=1}^k Q_{R_i}(g_i)
       =\sum_{i=1}^k g_i^\top\Gamma_{R_i}g_i,
 \qquad
 \sum_{i=1}^k\one^\top g_i=0.
\]
Put $c_i=\rho(R_i)$ and number the branches so that
$c_1\ge\cdots\ge c_k$.

Stone and Griffing~\cite[Corollaries~2.1--2.2 and
Proposition~2.1]{SG} obtained the following bounds and
equality case in terms of Schur complements.
For the bounds in terms of Steklov flows, see
He and Hua~\cite[Theorem~4.1]{HHflows}.
We give a direct proof using~\eqref{eq:cut}.

\begin{lemma}\label{lem:two}
If $c_1>c_2$, then $c_2<\mu(T)<c_1$.
If $c_1=c_2$, then $\mu(T)=c_1$ and every maximizer $g$
in \eqref{eq:cut} satisfies $g_i=0$ whenever $c_i<c_1$.
\end{lemma}
\begin{proof}
For $i=1,2$, let $h_i$ be the positive eigenvector of
$\Gamma_{R_i}$ for $c_i$ normalized by $\one^\top h_i=1$.
Take $g_1=h_1$, $g_2=-h_2$ and $g_i=0$ for $i>2$.
Then $\one^\top g=0$, so \eqref{eq:cut} gives
\[
 \mu(T)\ge\frac{Q_T(g)}{\norm{g}^2}
 =\frac{c_1\norm{h_1}^2+c_2\norm{h_2}^2}
        {\norm{h_1}^2+\norm{h_2}^2}
 \ge c_2.
\]
The last inequality is strict if $c_1>c_2$.

For any maximizer $g$ in \eqref{eq:cut}, we have
\[
 \mu(T)\norm{g}^2
 =\sum_{i=1}^k g_i^\top\Gamma_{R_i}g_i
 \le\sum_{i=1}^k c_i\norm{g_i}^2
 \le c_1\norm{g}^2.
\]
If $\mu(T)=c_1$, equality in the last inequality forces
$g_i=0$ whenever $c_i<c_1$. This proves the assertion
for $c_1=c_2$, since the two bounds then coincide.
If $c_1>c_2$ and $\mu(T)=c_1$, then $g_i=0$ for $i>1$.
Equality in the first inequality forces $g_1$ to be a
nonzero multiple of $h_1$, since $c_1$ is simple. This
contradicts $\one^\top g=0$, so $\mu(T)<c_1$.
\end{proof}

By \eqref{eq:cut}, $\mu(T)\le z$ if and only if
\[
z\norm{g}^2-Q_T(g)
=\sum_i\bigl(z\norm{g_i}^2-Q_{R_i}(g_i)\bigr)\ge0
\]
for every $g\in\one^\perp$. The only condition linking
the branches is $\sum_i\one^\top g_i=0$. Once the sum
on each branch is fixed, we can minimize the terms
independently.

Consider a branch $R$ and fix $\one^\top g=\sigma$.
For $z>\rho(R)$, the matrix $K=zI-\Gamma_R$ is positive
definite and
\[
z\norm{g}^2-Q_R(g)=g^\top Kg.
\]
Cauchy--Schwarz in the inner product defined by $K$ gives
\[
\sigma^2
=\bigl((K^{-1}\one)^\top Kg\bigr)^2
\le(\one^\top K^{-1}\one)(g^\top Kg),
\]
with equality precisely when $g$ is a multiple of
$K^{-1}\one$. Put
\[
H_R(z)=\one^\top(zI-\Gamma_R)^{-1}\one
\qquad(z>\rho(R)).
\]
It follows that
\begin{equation}\label{eq:constrained}
	\min_{\one^\top g=\sigma}
	\bigl(z\norm{g}^2-Q_R(g)\bigr)
	=\frac{\sigma^2}{H_R(z)}
	\qquad(\sigma\in\R),
\end{equation}
with the minimum attained at
$g=\sigma K^{-1}\one/H_R(z)$.

We next consider branches $R_1,\ldots,R_k$ at a vertex
and prescribe only the sum over all their leaves.
For $z>\max_i\rho(R_i)$, apply the same argument to the
block diagonal matrix $K$ with blocks $zI-\Gamma_{R_i}$.
Since its inverse has blocks $(zI-\Gamma_{R_i})^{-1}$,
we have $\one^\top K^{-1}\one=\sum_i H_{R_i}(z)$. Hence
\begin{equation}\label{eq:joint}
	\min_{\sum_i\one^\top g_i=\sigma}
	\sum_i\bigl(z\norm{g_i}^2-Q_{R_i}(g_i)\bigr)
	=\frac{\sigma^2}{\sum_i H_{R_i}(z)},
\end{equation}
where $g_i\in\R^{\partial R_i}$.

We can also compute the minimum in \eqref{eq:constrained}
in terms of the branches at the root of $R$.
Suppose this root is not a leaf. We call the branches
there that do not contain the first edge of $R$ its
\emph{child branches}. Let $S$ range over them and put
\[
A_R(z)=\sum_S H_S(z)
\qquad(z>\max_S\rho(S)).
\]
If $\one^\top g=\sigma$, the first edge contributes
$\sigma^2$ to $Q_R(g)$. Thus
\[
Q_R(g)=\sigma^2+\sum_S Q_S(g_S),
\qquad \sum_S\one^\top g_S=\sigma,
\]
where $g_S$ is the restriction of $g$ to $\partial S$.
Applying \eqref{eq:joint} to the child branches gives
\begin{equation}\label{eq:parent}
	\min_{\one^\top g=\sigma}
	\bigl(z\norm{g}^2-Q_R(g)\bigr)
	=\frac{\sigma^2}{A_R(z)}-\sigma^2
	=\sigma^2\left(\frac1{A_R(z)}-1\right).
\end{equation}
Unlike \eqref{eq:constrained}, which requires $z>\rho(R)$,
\eqref{eq:parent} requires only $z>\max_S\rho(S)$.

\begin{lemma}\label{lem:rec}
Suppose $R$ has at least one child branch. On
$(\max_S\rho(S),\infty)$, $A_R$ is strictly decreasing
and the equation $A_R(z)=1$ has the unique solution
$z=\rho(R)$. Moreover,
\begin{equation}\label{eq:H}
 H_R(z)=\frac{A_R(z)}{1-A_R(z)}\qquad(z>\rho(R)).
\end{equation}
\end{lemma}
\begin{proof}
For each child branch $S$, choose an orthonormal eigenbasis
$\{\psi_j\}$ of $\Gamma_S$ with eigenvalues $\gamma_j$,
where $\gamma_1=\rho(S)$ and $\psi_1>0$.
Expanding $\one$ in this basis gives
\[
 H_S(z)=\sum_j\frac{(\one^\top\psi_j)^2}{z-\gamma_j}
 \qquad(z>\rho(S)).
\]
All numerators are nonnegative and the first is positive.
Thus $H_S$ decreases continuously and strictly from infinity
to zero. The same holds for $A_R$ on $(\max_S\rho(S),\infty)$,
since at least one summand tends to infinity at the left
endpoint. Hence $A_R(z)=1$ has a unique solution $z_0$ there.

At $z=z_0$ the minimum in \eqref{eq:parent} is zero for
every $\sigma$. Taking $\sigma=\one^\top g$ gives
$Q_R(g)\le z_0\norm{g}^2$ for every $g$, and taking
$\sigma=1$ gives equality for some nonzero $g$. By the
Rayleigh principle, $\rho(R)=z_0>\max_S\rho(S)$
(see also He and Hua~\cite[Lemma~3.9(3)]{HHflows}).
For $z>\rho(R)$, comparing \eqref{eq:constrained} and
\eqref{eq:parent} at $\sigma=1$ gives
$1/H_R(z)=1/A_R(z)-1$, which proves \eqref{eq:H}.
\end{proof}

We now show that $\B(n)$ minimizes $\rho(R)$ among branches
with $n$ leaves and maximum degree at most $D$. A rooted tree
is a \emph{complete $b$-ary tree} if every nonleaf has exactly
$b$ children and all leaves have the same depth.

\begin{lemma}\label{lem:branch-bound}
Let $R$ be a branch with $n$ leaves and maximum degree
at most $D$. Then
\[
 \rho(R)\ge\frac{Q_R(\one)}{n}\ge\frac{bn-1}{b-1}.
\]
Equality holds in the second inequality precisely when the
tree below the first edge is a complete $b$-ary tree.
In this case equality also holds in the first inequality.
\end{lemma}
\begin{proof}
The first inequality follows by taking $\one$ in the
Rayleigh quotient for $\Gamma_R$. The first edge contributes
$n^2$ to $Q_R(\one)$. By Andriantiana, Dadedzi and
Wagner~\cite[Section~2]{ADW}, the remaining edges contribute
at least $n(n-1)/(b-1)$, with the stated equality condition.
This gives the second inequality.

Suppose the tree below the first edge is a complete $b$-ary
tree of depth $h\ge0$, so $n=b^h$. For a leaf $x$, the sum of
row $x$ of $\Gamma_R$ counts each edge on the path from the
attachment vertex to $x$ once for each leaf below that edge.
Thus every row has sum $\sum_{i=0}^h b^i=(bn-1)/(b-1)$.
Since $\one$ is a positive eigenvector, this sum equals
$\rho(R)$ (see also~\cite[Lemma~4.2]{WW}).
\end{proof}

When $n=b^h$, Lemma~\ref{lem:branch-bound} shows that
$\B(n)$ is the unique minimizer. For general $n$, we use
Lemma~\ref{lem:rec} to compare the sums $A_R(z)=\sum_S H_S(z)$
as we vary the numbers of leaves in the child branches.

A division $n=n_1+\cdots+n_k$ into nonnegative integers is
\emph{balanced} if any two parts differ by at most one.
For $n\ge2$, the numbers of leaves in the child branches of
$\B(n)$, with zeros added if necessary, form a balanced
division of $n$ into $b$ parts by Step~3 of
Definition~\ref{def:balanced}.

For a real sequence $f_0,\ldots,f_N$, write
$d_j=f_j-f_{j-1}$ for $1\le j\le N$. We call the sequence
\emph{discretely convex} if $d_1\le\cdots\le d_N$.
For a fixed integer $k\ge1$, put
\[
 S_n=\min_{\substack{n_1+\cdots+n_k=n\\
         n_i\in\{0,\ldots,N\}}}
     \sum_{i=1}^k f_{n_i}
 \qquad(0\le n\le kN).
\]

\begin{lemma}\label{lem:balance}
Suppose $(f_j)$ is discretely convex.
Every balanced division attains $S_n$, and if
$d_1<\cdots<d_N$, no other division does.
Moreover, $(S_n)$ is discretely convex, with
$S_{n+1}-S_n=d_{\floor{n/k}+1}$ for $0\le n<kN$.
\end{lemma}
\begin{proof}
Take $k$ copies of the list $d_1,\ldots,d_N$.
A division of $n$ selects the first $n_i$ terms of copy $i$,
and
\[
 \sum_{i=1}^k f_{n_i}
 =kf_0+\sum_{i=1}^k\sum_{j=1}^{n_i}d_j.
\]
In a balanced division, $n_i\le n_j+1$ for all $i,j$,
so no selected term exceeds any omitted term. Thus a
balanced division selects the $n$ smallest terms and
attains $S_n$. If $d_1<\cdots<d_N$ and $n_i\ge n_j+2$,
the selected term $d_{n_i}$ in copy $i$ exceeds the omitted
term $d_{n_j+1}$ in copy $j$, so the division cannot
attain $S_n$.

In nondecreasing order, the $kN$ terms are $d_1,\ldots,d_N$,
each repeated $k$ times. Since $S_n-kf_0$ is the sum of the
first $n$ terms, $S_{n+1}-S_n=d_{\floor{n/k}+1}$.
These differences are nondecreasing, as required.
\end{proof}

Write $H_n=H_{\B(n)}$ for $n\ge1$ and set $H_0=0$.
Since $\B(1)$ is a single edge, $\rho_1=1$ and
$H_1(z)=1/(z-1)$ for $z>1$.

For $n\ge0$, write $n=bi+j$ with $0\le j<b$.
A balanced division of $n$ into $b$ parts has $b-j$
parts equal to $i$ and $j$ parts equal to $i+1$.
Accordingly, put
\begin{equation}\label{eq:A}
 A_n(z)=(b-j)H_i(z)+jH_{i+1}(z),
\end{equation}
where the last term is omitted if $j=0$.
Thus $A_0=0$, $A_1=H_1$ and $A_n=A_{\B(n)}$ for $n\ge2$.
For $n\ge2$, Lemma~\ref{lem:rec} gives $A_n(\rho_n)=1$
and $H_n(z)=A_n(z)/(1-A_n(z))$ for $z>\rho_n$.

For $2\le n\le b$, the $n$ child branches of $\B(n)$ are
single edges, so $A_n(z)=nH_1(z)=n/(z-1)$ for $z>1$.
Solving $A_n(z)=1$ gives $\rho_n=n+1$, and hence
\[
 H_n(z)=\frac{A_n(z)}{1-A_n(z)}
       =\frac{n}{z-n-1}\qquad(z>n+1).
\]
For $n\ge2$, put $\tau_n=\rho_{\ceil{n/b}}$, where
$\ceil{n/b}$ is the largest number of leaves in a child
branch of $\B(n)$.

\begin{lemma}\label{lem:convex}
The sequence $(\rho_n)_{n\ge1}$ is strictly increasing.
For $N\ge2$ and $z>\tau_N$, the successive differences of
$A_0(z),\ldots,A_N(z)$ are positive and nondecreasing.
For $N\ge1$ and $z>\rho_N$, those of
$H_0(z),\ldots,H_N(z)$ are positive and strictly increasing.
\end{lemma}
\begin{proof}
We use strong induction on $N$. For $N=1$, we have
$H_1(z)>H_0(z)$ for $z>1$. Let $N\ge2$ and put
$k=\ceil{N/b}<N$. By induction, the largest spectral radius
among the child branches of $\B(N)$ is $\rho_k=\tau_N$.
Thus $A_N$ is defined on $(\tau_N,\infty)$ and
$\rho_N>\tau_N$ by Lemma~\ref{lem:rec}.

Fix $z>\tau_N=\rho_k$. By induction, the successive
differences of $H_0(z),\ldots,H_k(z)$ are positive and
strictly increasing. By \eqref{eq:A} and
Lemma~\ref{lem:balance}, we obtain the successive differences
of $A_0(z),\ldots,A_N(z)$ by repeating each of these
differences $b$ times in order and taking the first $N$
terms. They are therefore positive and nondecreasing.

For $N=2$, we have $\rho_2=3>\rho_1$. For $N\ge3$,
$\tau_N\ge\tau_{N-1}$ by induction. Since $\rho_N>\tau_N$,
taking $z=\rho_N$ gives
\[
 A_{N-1}(\rho_N)<A_N(\rho_N)=1=A_{N-1}(\rho_{N-1}).
\]
By Lemma~\ref{lem:rec}, $A_{N-1}$ is strictly decreasing
on $(\tau_{N-1},\infty)$, so $\rho_N>\rho_{N-1}$.

Now fix $z>\rho_N$. Since $A_N(z)<A_N(\rho_N)=1$, we have
$0=A_0<A_1<\cdots<A_N<1$, where we omit $z$ from the notation.
Using $A_2=2A_1=2H_1$ and \eqref{eq:H}, we obtain
\[
 H_1-H_0=H_1<H_2-H_1
 =H_1\frac{1+A_2}{1-A_2}
 <\frac{H_1}{(1-A_2)^2}.
\]
For $3\le n\le N$, \eqref{eq:H} gives
\[
 H_n-H_{n-1}
 =\frac{A_n-A_{n-1}}{(1-A_n)(1-A_{n-1})}.
\]
The numerators are nondecreasing and at least $A_2-A_1=H_1$.
The denominators decrease strictly and are less than
$(1-A_2)^2$. Hence these differences increase strictly and
all exceed $H_2-H_1$.
\end{proof}

We now compare branches with the same number of leaves.
We first replace each child branch by a balanced branch
with the same number of leaves and then distribute the
leaves as evenly as possible among the child branches.

\begin{proposition}\label{prop:branch}
	Let $R$ be a branch with $n$ leaves and maximum degree
	at most $D$. Then $\rho(R)\ge\rho_n$ and
	$H_R(z)\ge H_n(z)$ for $z>\rho(R)$.
	If $n\ge2$, then
	\begin{equation}\label{eq:balance}
		A_R(z)\ge A_n(z)\qquad(z>\max_S\rho(S)),
	\end{equation}
	where $S$ ranges over the child branches of $R$.
	In each case, equality holds precisely when $R\cong\B(n)$.
\end{proposition}

\begin{proof}
	We use induction on the number of edges, since a child
	branch may have as many leaves as $R$ but always has
	fewer edges. If $n=1$, then $R$ is a path of length $h\ge1$,
	so $\rho(R)=h$ and $H_R(z)=1/(z-h)$. Both inequalities
	follow, with equality precisely when $h=1$.
	
	Suppose $n\ge2$. List the numbers of leaves in the child
	branches of $R$ as $n_1\ge\cdots\ge n_b$, adding zeros
	if necessary. Since $\sum_{i=1}^b n_i=n$, we have
	$n_1\ge\ceil{n/b}$. Applying the induction hypothesis to
	a child branch with $n_1$ leaves gives
	$\max_S\rho(S)\ge\rho_{n_1}$. Hence, by
	Lemma~\ref{lem:convex},
	\[
	\rho(R)>\max_S\rho(S)\ge\rho_{n_1}
	\ge\rho_{\ceil{n/b}}=\tau_n,
	\]
	where the first inequality follows from Lemma~\ref{lem:rec}.
	
	Fix $z>\max_S\rho(S)$. Since $z>\rho_{n_1}$, the successive
	differences of $H_0(z),\ldots,H_{n_1}(z)$ increase strictly
	by Lemma~\ref{lem:convex}. Applying the induction hypothesis
	to each child branch and then Lemma~\ref{lem:balance},
	we obtain
	\[
	A_R(z)=\sum_S H_S(z)
	\ge\sum_{i=1}^b H_{n_i}(z)\ge A_n(z).
	\]
	Equality in the first inequality holds precisely when
	every child branch is balanced, and equality in the second
	holds precisely when $n_1,\ldots,n_b$ form a balanced
	division of $n$. Together these conditions are equivalent
	to $R\cong\B(n)$.
	
	Since $\rho(R)>\max_S\rho(S)$, taking $z=\rho(R)$ in
	\eqref{eq:balance} gives
	\[
	A_n(\rho(R))\le A_R(\rho(R))=1=A_n(\rho_n).
	\]
	As $A_n$ is strictly decreasing on $(\tau_n,\infty)$,
	we obtain $\rho(R)\ge\rho_n$, with equality precisely
	when $R\cong\B(n)$. For $z>\rho(R)$, we have
	$0<A_n(z)\le A_R(z)<1$. Applying the strictly increasing
	function $x\mapsto x/(1-x)$ and using \eqref{eq:H} gives
	$H_R(z)\ge H_n(z)$ with the same equality condition.
\end{proof}

For the next section we need a comparison that holds for
all $z>\tau_n$, even when $A_R(z)$ is undefined.

\begin{corollary}\label{cor:branch}
Let $R$ be a branch with $n\ge2$ leaves and maximum degree
at most $D$. For every $z>\tau_n$, there exists
$g\in\R^{\partial R}$ such that $
 \one^\top g=1$ and $z\norm{g}^2-Q_R(g)\le\frac1{A_n(z)}-1.$
The inequality can be made strict if and only if
$R\not\cong\B(n)$.
\end{corollary}

\begin{proof}
	Let $S$ range over the child branches of $R$.
	If $z>\max_S\rho(S)$, then \eqref{eq:parent} and
	Proposition~\ref{prop:branch} give
	\[
	\min_{\one^\top g=1}
	\bigl(z\norm{g}^2-Q_R(g)\bigr)
	=\frac1{A_R(z)}-1
	\le\frac1{A_n(z)}-1,
	\]
	with equality precisely when $R\cong\B(n)$.
	
	Otherwise, choose a child branch $S$ with $\rho(S)\ge z$.
	Take a positive eigenvector of $\Gamma_S$ for $\rho(S)$,
	normalize it to have sum one and extend it by zero to the
	other leaves of $R$. Denote the resulting vector by $g$.
	Since the first edge of $R$ contributes $1$ to $Q_R(g)$,
	we have
	\[
	z\norm{g}^2-Q_R(g)
	=(z-\rho(S))\norm{g}^2-1
	\le-1<\frac1{A_n(z)}-1.
	\]
\end{proof}

\section{The optimal split}\label{sec:edge}

Fix $\ell>D\ge3$. We first show that every tree in
$\T(\ell,D)$ has a split $p+q$ with $p\le q\le bp$.
We then minimize $\mu$ for each such split and compare
the resulting minima.

A \emph{leaf centroid} of $T$ is a vertex minimizing the sum
of its distances to the leaves. By Wang~\cite[Proposition~3.1]{Wang}
and Guo and Zhou~\cite[Lemma~2.2]{GZ}, a vertex $v$ is a leaf
centroid if and only if each component of $T-v$ contains at
most half the leaves of $T$.

Choose a leaf centroid $v$ of $T\in\T(\ell,D)$.
Since $\ell-1>\ell/2$, $v$ is an interior vertex.
Let $p$ be the largest number of leaves in a branch at $v$.
The first edge of such a branch gives a split $p+q$, where
$q=\ell-p$. Since $v$ has at most $D$ branches, $\ell\le Dp$.
This and the centroid criterion give
\begin{equation}\label{eq:range}
 m=\ceil{\ell/D}\le p\le\floor{\ell/2},\qquad p\le q\le bp.
\end{equation}

Now fix a split $p+q$ satisfying \eqref{eq:range} and put
$\theta_p=\mu(\E(p,q))$. For any $T\in\T(\ell,D)$ with
this split, choose an edge $vw$ so that the branch at $v$
through $w$ has $p$ leaves. Since $p,q\ge2$, both ends
are interior vertices. Neither is required to be a leaf
centroid. In $\E(p,q)$, take $vw$ to be the initial edge.

\begin{proposition}\label{prop:edge}
	Among all trees in $\T(\ell,D)$ with the given split
	$p+q$, $\E(p,q)$ minimizes $\mu$.
	\begin{enumerate}
		\item[\textup{(i)}] If $\ceil{q/b}=p$, then $\theta_p=\rho_p$.
		A tree $T$ attains the minimum if and only if every
		branch $R$ at $v$ satisfies $\rho(R)\le\rho_p$.
		\item[\textup{(ii)}] If $\ceil{q/b}<p$, then $\E(p,q)$ is
		the unique minimizer and $\theta_p$ is the unique solution
		of
		\begin{equation}\label{eq:split}
			\frac1{A_p(z)}+\frac1{A_q(z)}=1,
			\qquad \tau_q<z<\rho_p.
		\end{equation}
	\end{enumerate}
\end{proposition}

\begin{proof}
	In $\E(p,q)$ the branch at $v$ through $w$ is $\B(p)$.
	The other branches at $v$ are balanced, and the largest
	has $\ceil{q/b}\le p$ leaves. Thus the two largest branch
	spectral radii at $v$ are $\rho_p$ and
	$\tau_q=\rho_{\ceil{q/b}}$ by Lemma~\ref{lem:convex}.
	
	\textup{(i)} Suppose $\ceil{q/b}=p$. The two radii coincide,
	so $\theta_p=\rho_p$ by Lemma~\ref{lem:two}.
	In any tree $T$ with the given split, the branch at $v$
	through $w$ has $p$ leaves. Since the remaining $q$ leaves
	lie in at most $b$ other branches at $v$, one of them has
	at least $\ceil{q/b}=p$ leaves. By Proposition~\ref{prop:branch}
	and Lemma~\ref{lem:convex}, both branches have spectral
	radius at least $\rho_p$. Lemma~\ref{lem:two} therefore gives
	$\mu(T)\ge\rho_p=\theta_p$,
	with equality if and only if every branch at $v$ has
	spectral radius at most $\rho_p$.
	
	\textup{(ii)} Suppose $\ceil{q/b}<p$. The two radii are
	now distinct, so Lemma~\ref{lem:two} gives
	$\tau_q<\theta_p<\rho_p$.
	Let $g$ be a maximizer in \eqref{eq:cut} for $\E(p,q)$.
	Apart from $vw$, all edges belong to the child branches
	of $\B(p)$ and $\B(q)$. Since $p\le q$, each such branch
	$C$ has spectral radius at most $\tau_q$. If the sum of
	$g$ on either side of $vw$ were zero, both sums would
	be zero and $vw$ would contribute nothing to
	$Q_{\E(p,q)}(g)$. Writing $g_C$ for the restriction of
	$g$ to $\partial C$, we would then have
	\[
	\theta_p\norm{g}^2
	=Q_{\E(p,q)}(g)
	=\sum_C Q_C(g_C)
	\le\tau_q\sum_C\norm{g_C}^2
	=\tau_q\norm{g}^2,
	\]
	contrary to $\theta_p>\tau_q$. We may therefore scale
	$g$ to have sum $1$ on the $w$ side of $vw$ and $-1$
	on the $v$ side.
	
	Put $z=\theta_p$. For any vector $g$ with these two sums,
	the edge $vw$ contributes $1$ to $Q_{\E(p,q)}(g)$, so
	\[
	z\norm{g}^2-Q_{\E(p,q)}(g)
	=\sum_C\bigl(z\norm{g_C}^2-Q_C(g_C)\bigr)-1.
	\]
	The left side has minimum zero, since it is nonnegative
	by \eqref{eq:cut} and vanishes at the normalized maximizer.
	As the sum of $g$ on each side of $vw$ is fixed, we can
	minimize the contributions from the two sides independently.
	Since $z>\tau_q\ge\tau_p$, we may apply \eqref{eq:joint}
	separately to the child branches of $\B(p)$ and $\B(q)$.
	The sums of $H_C(z)$ over these two groups of branches
	are $A_p(z)$ and $A_q(z)$, respectively. Hence
	$0=\frac1{A_p(z)}+\frac1{A_q(z)}-1$.
	Thus $\theta_p$ satisfies \eqref{eq:split}. By
	Lemma~\ref{lem:rec}, both $A_p$ and $A_q$ are positive
	and strictly decreasing on $(\tau_q,\infty)$. The left
	side of \eqref{eq:split} is therefore strictly increasing
	there, so the solution is unique.
	
	Now let $T\in\T(\ell,D)$ have the same split and suppose
	$T\not\cong\E(p,q)$. Let $R$ be the branch at $v$ through
	$w$ and $S$ the branch at $w$ through $v$. They have $p$
	and $q$ leaves, respectively. At least one of them is not
	balanced, since otherwise the construction of $\E(p,q)$
	starting with $vw$ would give $T$. By
	Corollary~\ref{cor:branch}, we can choose
	$x\in\R^{\partial R}$ and $y\in\R^{\partial S}$ with
	$\one^\top x=\one^\top y=1$ such that
	\[
	z\norm{x}^2-Q_R(x)\le\frac1{A_p(z)}-1,\qquad
	z\norm{y}^2-Q_S(y)\le\frac1{A_q(z)}-1,
	\]
	with at least one strict inequality.
	
	Let $g\in\R^{\partial T}$ agree with $x$ on $\partial R$
	and with $-y$ on $\partial S$. Then $\one^\top g=0$.
	For every edge other than $vw$, summing on the side
	away from $vw$ gives the same contribution to $Q_T(g)$
	as to $Q_R(x)$ or $Q_S(y)$. The edge $vw$ contributes
	$1$ to each of the three forms, so
	$Q_T(g)=Q_R(x)+Q_S(y)-1$. Using \eqref{eq:split},
	we obtain
	\begin{equation}\label{eq:edge}
		\begin{aligned}
			z\norm{g}^2-Q_T(g)
			=\bigl(z\norm{x}^2-Q_R(x)\bigr)
			  +\bigl(z\norm{y}^2-Q_S(y)\bigr)+1<0.
		\end{aligned}
	\end{equation}
	Thus \eqref{eq:cut} gives
	$\mu(T)\ge\frac{Q_T(g)}{\norm{g}^2}>z=\theta_p$.
\end{proof}

The condition $p\ge m$ in Proposition~\ref{prop:edge}
cannot be omitted. For example, take $(\ell,D)=(9,3)$,
so $m=3$. The three branches at the root of $T^*(9,3)$
are copies of $B_2(3)$, each with a child branch having
two leaves. Thus $T^*(9,3)$ admits the split $2+7$.
In $E_2(2,7)$ the seven leaves are divided into groups
of three and four, so the branches at that end of the
initial edge are $B_2(2)$, $B_2(3)$ and $B_2(4)$.
Since $\rho_2<\rho_3<\rho_4$, Lemma~\ref{lem:two} gives
$\mu(E_2(2,7))>\rho_3=\mu(T^*(9,3))$.

To minimize $\mu$ over $\T(\ell,D)$, however, it suffices
that each tree admit one split satisfying \eqref{eq:range}.
For any $T\in\T(\ell,D)$ the leaf centroid argument gives
such a split $p+q$, and Proposition~\ref{prop:edge} gives
$\mu(T)\ge\theta_p$. Thus the minimum of $\mu$ is attained
among the finitely many trees $\E(p,\ell-p)$ with
$m\le p\le\floor{\ell/2}$. In particular, the maximum
defining $\lambda(\ell,D)$ is attained and
\begin{equation}\label{eq:min}
	\frac1{\lambda(\ell,D)}
	=\min_{m\le p\le\floor{\ell/2}}\theta_p.
\end{equation}

\subsection{Comparison of splits}

Since $\E(m,\ell-m)=\Ts$, it remains to compare
$\theta_m=\mu(\Ts)$ with $\theta_p$.
For the rest of this section, $p+q$ denotes a split with
$m<p\le q$ unless otherwise stated.
Write $\ell=D(m-1)+a$ with $1\le a\le D$.
The root of $\Ts$ has $a$ branches isomorphic to $\B(m)$
and $D-a$ branches isomorphic to $\B(m-1)$.

\begin{lemma}\label{lem:split-comparison}
	We have $\rho_{m-1}<\theta_m\le\rho_m$, with equality
	on the right if and only if $a\ge2$.
	If $q>b(m-1)$, then $\theta_p>\theta_m$.
	If $q\le b(m-1)$, then $\theta_p\le\theta_m$ if and only if
	$\frac1{A_p(\theta_m)}+\frac1{A_q(\theta_m)}\ge1$.
\end{lemma}

\begin{proof}
	If $a\ge2$, the two largest branch spectral radii at
	the root of $\Ts$ are both $\rho_m$. If $a=1$, they
	are $\rho_m$ and $\rho_{m-1}$. The first assertion
	follows from Lemma~\ref{lem:two}.

	Since $\ell\le Dm$, we have $q=\ell-p<\ell-m\le bm$,
	so $\ceil{q/b}\le m<p$. By
	Proposition~\ref{prop:edge}\textup{(ii)}, $\theta_p$
	is the unique solution of \eqref{eq:split}.
	If $q>b(m-1)$, then $\ceil{q/b}=m$, so
	$\theta_p>\tau_q=\rho_m\ge\theta_m$.

	If $q\le b(m-1)$, then $\ceil{q/b}\le m-1$, and hence
	$\tau_q\le\rho_{m-1}<\theta_m\le\rho_m<\rho_p$.
	Thus both $\theta_p$ and $\theta_m$ lie in
	$(\tau_q,\rho_p)$. The left side of \eqref{eq:split}
	is strictly increasing on this interval and equals
	one at $\theta_p$. Its value at $\theta_m$ is therefore
	at least one if and only if $\theta_p\le\theta_m$.
\end{proof}

We first consider double stars. If $q\le b$, then
$\E(p,q)=S(p,q)$. The formula
$\lambda_2(S(p,q))=\ell/(pq+\ell)$~\cite{LZ,YYmin} gives
\begin{equation}\label{eq:star}
	\theta_p=1+\frac{pq}{\ell}.
\end{equation}

\begin{lemma}\label{lem:two-parts}
	Suppose $m=2$, so $\ell=D+a$. Then $\theta_p<\theta_2$
	if and only if $p=3$ and $(\ell,D)$ is one of
	$(6,4),(7,5),(8,6)$.
	We have $\theta_p=\theta_2$ if and only if
	$(\ell,D,p)$ is one of $(8,5,4),(8,6,4),(9,7,3)$.
\end{lemma}

\begin{proof}
	By Lemma~\ref{lem:split-comparison}, $\theta_p>\theta_2$
	if $q>b$, so we may assume $q\le b$. If $a=1$, then
	$\ell-2=b$, so \eqref{eq:star} also applies when $p=2$.
	Thus
	$\ell(\theta_p-\theta_2)=pq-2(\ell-2)=(p-2)(q-2)>0$.

	Now suppose $a\ge2$. By Lemma~\ref{lem:split-comparison},
	$\theta_2=\rho_2=3$, so \eqref{eq:star} gives
	$\ell(\theta_p-\theta_2)=pq-2\ell=(p-2)(q-2)-4$.
	Since $q\le D-1$ and $\ell\ge D+2$, we have
	$q+1\le D\le p+q-2$.
	If $p=3$, then $D=q+1$, $\ell=q+3$ and
	$\ell(\theta_3-\theta_2)=q-6$. Thus $\theta_3<\theta_2$
	for $q=3,4,5$ and $\theta_3=\theta_2$ for $q=6$.
	If $p\ge4$, then $(p-2)(q-2)\ge4$, so
	$\theta_p\ge\theta_2$, with equality if and only if
	$p=q=4$. In this case $\ell=8$ and $5\le D\le6$.
\end{proof}

In the next two lemmas we assume $m\ge3$.
Since $\theta_m>\rho_{m-1}$, the functions
$H_0,\ldots,H_{m-1}$ and hence, by \eqref{eq:A},
$A_0,\ldots,A_{b(m-1)}$ are defined at $\theta_m$.
Unless otherwise indicated, we evaluate $A_i$ and $H_i$
at this point.

For $q\le b(m-1)$, put $x=A_p$ and $y=A_q$.
By Lemma~\ref{lem:split-comparison}, this covers every split
with $\theta_p\le\theta_m$. Since $\theta_m\le\rho_m$,
Lemmas~\ref{lem:rec} and~\ref{lem:convex} give
$1=A_m(\rho_m)\le A_m<x\le y$.

The upper bound on $q$ ensures that each part in a balanced
division of $q$ into $b$ parts is at most $m-1$.
We also need a lower bound on these parts.

\begin{lemma}\label{lem:split-bounds}
	Suppose $\theta_p\le\theta_m$. Then $xy\le x+y$,
	$x\le2$ and $q\ge2b$.
	Moreover, if $b\ge3$, then $m\ge4$.
\end{lemma}

\begin{proof}
	By Lemma~\ref{lem:split-comparison}, $1/x+1/y\ge1$.
	Multiplying by $xy$ gives $xy\le x+y$.
	Since $x\le y$, we have $xy\le2y$ and hence $x\le2$.

	By Lemma~\ref{lem:convex}, the successive differences
	of $A_0,\ldots,A_q$ are nondecreasing. Since $A_0=0$,
	the average of the first $i$ differences is $A_i/i$.
	Comparing the averages for $i=m$ and $i=p$ gives
	$x/p\ge A_m/m\ge1/m$. Thus $x\ge p/m$ and $p\le2m$.
	If $m\ge4$, we add $q\ge\ell-2m$ and $2q\ge\ell$ to get
	\[
	3q\ge2(\ell-m)=2b(m-1)+2(a-1)\ge6b.
	\]

	Finally, let $m=3$. We claim that $b=2$.
	Suppose $b\ge3$. Then $3=\rho_2<\theta_3\le\rho_3=4$.
	Since $2q\ge\ell=2b+2+a\ge2b+3$, we have $q\ge b+2$.
	By Lemma~\ref{lem:convex} and \eqref{eq:A},
	\[
	y\ge A_{b+2}=(b-2)H_1+2H_2
	>2H_2=\frac4{\theta_3-3}\ge4.
	\]
	Together with $x\ge p/3\ge4/3$, this gives
	$1/x+1/y<3/4+1/4=1$, a contradiction.
	Thus $b=2$ and $q\ge p\ge4=2b$.
\end{proof}

At the vertex of $\E(p,q)$ initially given $q$ coins,
one branch has $p$ leaves and the other $b$ branches
divide the remaining $q$ leaves as evenly as possible.
We compare these branch sizes with those at the root
of $\Ts$. Put $s=A_{m-1}$ and $t=A_m$. Since
$\rho_{m-1}<\theta_m\le\rho_m$, we have
$0<s<1\le t<x\le y$.

If $a=1$, then $\ell-m=b(m-1)$, so
$A_{\ell-m}=bH_{m-1}=bs/(1-s)$ by
\eqref{eq:A} and \eqref{eq:H}. Applying \eqref{eq:split}
to $\Ts=\E(m,\ell-m)$ gives $1/t+(1-s)/(bs)=1$.
If $a\ge2$, then $\theta_m=\rho_m$ by
Lemma~\ref{lem:split-comparison}. Thus
\begin{equation}\label{eq:rt}
	\frac b t+\frac1s=b+1\quad\text{if }a=1,\qquad
	t=1\quad\text{if }a\ge2.
\end{equation}

To compare sums of $A_i$ and $H_i$, put
$f(h)=h/(1+h)$ for $h\ge0$. By \eqref{eq:H},
$A_i=f(H_i)$ for $2\le i\le m-1$. Since $f$ is concave,
Jensen's inequality gives
\[
\frac1{\sum_{i=1}^k f(h_i)}
\ge\frac1{kf\left(\frac1k\sum_{i=1}^k h_i\right)}
=\frac1{\sum_{i=1}^k h_i}+\frac1k
\]
for all $h_1,\ldots,h_k>0$.

\begin{lemma}\label{lem:transfer}
	Suppose $\theta_p\le\theta_m$. Then $x\ge bs$.
	If $a\ge2$ and $x=bs$, then $x=2-s$.
\end{lemma}

\begin{proof}
	Divide $q$ into $b$ parts as evenly as possible.
	By Lemmas~\ref{lem:split-comparison} and~\ref{lem:split-bounds},
	$2b\le q\le b(m-1)$, so each part lies between $2$ and $m-1$.
	Let $S$ be the sum of the $A_i$ over these parts,
	counting one term for each part of size $i$.
	Then $S\le bs$, and the corresponding sum of the $H_i$
	is $A_q=y$ by \eqref{eq:A}. The concavity estimate above
	and Lemma~\ref{lem:split-comparison} give
	\[
	\frac1x+\frac1S\ge\frac1x+\frac1y+\frac1b
	\ge1+\frac1b.
	\]
	
	Adding $p$ as another part gives a division of $\ell$
	into $D$ parts. A balanced division has $a$ parts of
	size $m$ and $D-a$ of size $m-1$. Hence
	Lemmas~\ref{lem:balance} and~\ref{lem:convex} give
	\[
	x+S\ge at+(D-a)s=t+bs+(a-1)(t-s).
	\]
	
	Suppose $x\le bs$. Then $S\ge t$, so both $x$ and $S$
	lie in $[t,bs]$. Since $x-t$ and $S-t$ are nonnegative,
	\[
	\begin{aligned}
		x+S-2t
		\le bs\left(\frac{x-t}{x}+\frac{S-t}{S}\right)=bs\left(2-t\left(\frac1x+\frac1S\right)\right)
		\le 2bs-Dst.
	\end{aligned}
	\]
	If $a=1$, then $Dst=t+bs$ by \eqref{eq:rt}, so
	$x+S\le t+bs$. If $a\ge2$, then $t=1$, so
	\[
	2+(b-1)s\le a+(D-a)s\le x+S\le2+(b-1)s.
	\]
	Thus in both cases the upper and lower bounds on $x+S$
	coincide, and equality holds throughout.
	
	Since $x>t$, equality in the first estimate for $x+S-2t$
	forces $x=bs$. If $a\ge2$, then
	$S=2+(b-1)s-bs=2-s>t$. The same equality therefore
	forces $S=bs$, giving $x=bs=2-s$.
\end{proof}

We now use Lemma~\ref{lem:transfer} to compare upper and
lower bounds on $x+y$.

\begin{lemma}\label{lem:degree-four}
	If $D\ge4$ and $m\ge3$, then $\theta_p>\theta_m$.
\end{lemma}

\begin{proof}
	Suppose $\theta_p\le\theta_m$. Since $b\ge3$,
	Lemmas~\ref{lem:split-bounds} and~\ref{lem:transfer} give
	$m\ge4$ and $3s\le bs\le x\le2$.
	
	By discrete convexity, each successive difference from
	$A_m$ to $A_q$ is at least $t-s$. Hence
	\[
	x\ge t+(p-m)(t-s),\qquad
	y\ge t+(q-m)(t-s).
	\]
	In particular, $x\ge2t-s\ge2-x/3$, so $x\ge3/2$.
	Since $xy\le x+y$ by Lemma~\ref{lem:split-bounds},
	we obtain
	\[
	x+y\le\frac{x^2}{x-1}
	=4+\frac{(2-x)^2}{x-1}\le6-x,
	\]
	where the last inequality follows from
	$0\le2-x\le x-1$.
	
	On the other hand, adding the lower bounds on $x$ and $y$
	gives
	\[
	x+y\ge2t+(\ell-2m)(t-s)\ge2t+(4+a)(1-s),
	\]
	since $\ell-2m=(b-1)(m-1)+a-2\ge4+a$.
	If $a\ge2$, this gives $x+y\ge2+6(1-s)$.
	If $a=1$, then $t>1$ and \eqref{eq:rt} gives
$2(t-1)\ge bs(t-1)=t(1-s)>1-s,$
	so $x+y>2+6(1-s)$.
	
	Since $3s\le x$, we conclude that $
	8-2x\le2+6(1-s)\le x+y\le6-x.$
	Thus $x\ge2$, so $x=2$ and equality holds throughout.
	The first equality gives $3s=x$, hence $x=bs$,
	and the second rules out $a=1$.
	Lemma~\ref{lem:transfer} now gives $x=2-s<2$,
	a contradiction.
\end{proof}

\subsection{The case \texorpdfstring{$D=3$}{D=3}}

In the next four lemmas we assume $D=3$ and $m\ge3$.
The proof of Lemma~\ref{lem:degree-four} used $x\ge3s$.
Here $b=2$, so if $\theta_p\le\theta_m$,
Lemma~\ref{lem:transfer} gives only $x\ge2s$.
We treat $3\le m\le5$ directly and use a second balanced
division for $m\ge6$. Both arguments use the following lemma.

\begin{lemma}\label{lem:binary-first}
	If $a=1$ and $p=m+1$, then $\theta_p>\theta_m$.
\end{lemma}

\begin{proof}
	Suppose $\theta_p\le\theta_m$. By
	Lemma~\ref{lem:split-bounds}, $x\le2$. Since $p=m+1$,
	discrete convexity gives $x-t\ge t-s$.
	
	To bound $x-t$ from above, note that $\ell=3m-2$ and
	$q=2m-3$. Thus $y=H_{m-2}+H_{m-1}>H_{m-1}$ by
	\eqref{eq:A}. By Lemma~\ref{lem:split-comparison},
	\eqref{eq:H} and \eqref{eq:rt},
	\[
	\frac{x-1}{x}\le\frac1y<\frac1{H_{m-1}}
	=\frac{1-s}{s}=\frac{2(t-1)}{t}.
	\]
	Subtracting $(t-1)/t$ from both ends gives
	$(x-t)/(xt)<(t-1)/t$. Since $t>1$ and $x\le2$,
	we obtain $t-s\le x-t<x(t-1)\le2(t-1).$
	Thus $t-1>1-s>0$. Hence $t+s>2$ and
	$t=2s(t-1)/(1-s)>2s$. It follows that
	$x\ge2t-s>t+s>2$, a contradiction.
\end{proof}

Recall that $H_1(z)=1/(z-1)$ and $H_2(z)=2/(z-3)$.
By \eqref{eq:A}, $A_3(z)=H_1(z)+H_2(z)$ and
$A_4(z)=2H_2(z)$. Solving $A_3(z)=1$ and $A_4(z)=1$
for $z>3$ gives $\rho_3=(7+\sqrt{17})/2$ and $\rho_4=7$.
By \eqref{eq:H},
\[
	H_3(z)=\frac{3z-5}{z^2-7z+8}\quad(z>\rho_3),\qquad
	H_4(z)=\frac4{z-7}\quad(z>\rho_4).
\]
Since $A_5(z)=H_2(z)+H_3(z)$ decreases for $z>\rho_3$
and $
A_5(29/3)=\frac3{10}+\frac{27}{38}>1
>\frac27+\frac{25}{38}=A_5(10),$
we have $29/3<\rho_5<10$.

\begin{lemma}\label{lem:binary-small}
	If $m\le5$, then $\theta_p>\theta_m$ except that
	$\theta_4=5<\theta_3$ for $\ell=8$ and
	$\theta_6=(39+2\sqrt{193})/7<\theta_5$ for $\ell=14$.
\end{lemma}

\begin{proof}
	Suppose $\theta_p\le\theta_m$. By
	Lemmas~\ref{lem:split-comparison} and~\ref{lem:split-bounds},
	$q\le2(m-1)$ and $x\le2$. Since $\theta_m\le\rho_m$
	and $A_p(z)$ decreases with $z$, we have
	$A_p(\rho_m)\le A_p(\theta_m)=x\le2$.
	We use this bound and the fact that $A_i(\rho_m)$
	increases with $i$.
	
	If $m=3$, then $4\le p\le q\le4$.
	If $m=4$, then $p\ge5$ and $\rho_4=7$, so
	$A_p(7)\ge A_5(7)=5/2$, a contradiction.
	If $m=5$, then $9<\rho_5<10$ and
	$H_2(\rho_5)+H_3(\rho_5)=1$. Hence
	\[
	H_3(\rho_5)=1-H_2(\rho_5)>1-H_2(9)=\frac23,
	\qquad H_4(\rho_5)>H_4(10)=\frac43.
	\]
	Thus $A_7(\rho_5)=H_3(\rho_5)+H_4(\rho_5)>2$,
	so $p<7$ and therefore $p=6$.
	
	We are left with $m=3$ or $5$, and in both cases
	$p=m+1$. Since $q=2m-4+a\le2(m-1)$, we have $a\le2$.
	Lemma~\ref{lem:binary-first} rules out $a=1$.
	Thus $a=2$, and the only possible splits are
	$4+4$ and $6+8$.
	
	In both cases $\theta_m=\rho_m$ by
	Lemma~\ref{lem:split-comparison}. For $4+4$,
	\eqref{eq:split} reduces to $(z-3)/2=1$,
	so $\theta_4=5<\rho_3$.
	For $6+8$, substituting $A_6(z)=2H_3(z)$ and
	$A_8(z)=2H_4(z)$ in \eqref{eq:split} gives
	$
	\frac{z^2-7z+8}{2(3z-5)}+\frac{z-7}{8}=1,$
	which is equivalent to $7z^2-78z+107=0$.
	By Proposition~\ref{prop:edge}\textup{(ii)},
	$\theta_6>\tau_8=\rho_4=7$, so $\theta_6$ is the
	larger root. Since $\sqrt{193}<14$, we obtain
$\theta_6=\frac{39+2\sqrt{193}}7
	<\frac{67}7<\frac{29}3<\rho_5.$
\end{proof}
In both exceptional cases of Lemma~\ref{lem:binary-small},
we have $\theta_m=\rho_m$ and $s<2/3$. Indeed,
$s=A_2(\rho_3)<A_2(4)=2/3$ for $\ell=8$ and
$s=A_4(\rho_5)<A_4(9)=2/3$ for $\ell=14$.
For $m\ge6$ the inequality goes the other way.

\begin{lemma}\label{lem:threshold}
	If $m\ge6$, then $s>2/3$.
\end{lemma}

\begin{proof}
	Put $j=\floor{m/2}\ge3$. Recall that $t=A_m\ge1$
	and $A_i=H_i/(1+H_i)$ for $2\le i\le m-1$.
	
	If $m=2j$, then $H_j=t/2\ge1/2$ by \eqref{eq:A},
	so $A_j\ge1/3$. Since $2j-2>j$,
	Lemma~\ref{lem:convex} gives
	$2H_{j-1}=A_{2j-2}>A_j\ge1/3$.
	Thus $s=H_{j-1}+H_j>1/6+1/2=2/3$.
	
	Now let $m=2j+1$. Suppose $s=2H_j\le2/3$.
	Then $H_j\le1/3$ and $H_{j+1}=t-H_j\ge2/3$,
	so $A_j\le1/4$ and $A_{j+1}\ge2/5$.
	By Lemma~\ref{lem:convex}, each of the $j-1$
	successive differences from $A_{j+1}$ to $A_{2j}$
	is at least $A_{j+1}-A_j$. Since $j\ge3$, we obtain
	\[
	s=A_{2j}
	\ge A_{j+1}+(j-1)(A_{j+1}-A_j)
	\ge\frac25+2\left(\frac25-\frac14\right)>\frac23,
	\]
	a contradiction.
\end{proof}
 In Lemma~\ref{lem:transfer} we compared the division of
 $\ell$ into $p,\floor{q/2},\ceil{q/2}$ with the balanced
 division into three parts. We now split each part of
 both divisions into two as evenly as possible and sum
 the $A_i$ over the resulting six parts. Thus a part of
 size $n$ contributes
 \[
 L_n=A_{\floor{n/2}}+A_{\ceil{n/2}}
 \qquad(0\le n\le2(m-1)).
 \]
 By Lemma~\ref{lem:balance}, the successive differences
 of $(L_n)$ are those of $A_0,\ldots,A_{m-1}$, each
 repeated twice. Hence $(L_n)$ is strictly increasing
 and discretely convex by Lemma~\ref{lem:convex}.
 
 \begin{lemma}\label{lem:second-division}
 	If $m\ge6$ and $\theta_p\le\theta_m$, then
 	$L_p\le1$ and $aL_m+(3-a)L_{m-1}\le9/5$.
 \end{lemma}
 
 \begin{proof}
 	Since $m\ge6$, we have $p\ge7$ and $q\ge\ell/2\ge8$.
 	By Lemma~\ref{lem:split-comparison},
 	$q\le2(m-1)$ and $1/x+1/y\ge1$.
 	
 	For $n=p,q$, divide $n$ into two parts as evenly
 	as possible. Both parts lie between $2$ and $m-1$.
 	The corresponding $A_i$ sum to $L_n$ and the $H_i$
 	sum to $A_n$ by \eqref{eq:A}. Since $A_i=f(H_i)$,
 	the concavity estimate preceding Lemma~\ref{lem:transfer}
 	gives
 	\[
 	\frac1{L_p}\ge\frac1x+\frac12,\qquad
 	\frac1{L_q}\ge\frac1y+\frac12.
 	\]
 	
 	Now divide each of the two parts of $q$ in the same
 	way. Since $q\ge8$, all four new parts have size at
 	least two. The corresponding $H_i$ sum to
 	$A_{\floor{q/2}}+A_{\ceil{q/2}}=L_q$ by \eqref{eq:A}.
 	Applying the same estimate to these four terms gives
 	\[
 	\frac1{L_{\floor{q/2}}+L_{\ceil{q/2}}}
 	\ge\frac1{L_q}+\frac14
 	\ge\frac1y+\frac34
 	\ge\frac74-\frac1x.
 	\]
 	
 	By Lemmas~\ref{lem:split-bounds}, \ref{lem:transfer}
 	and~\ref{lem:threshold}, we have $4/3<2s\le x\le2$.
 	Thus $1/2\le1/x<3/4$, and in particular
 	$1/L_p\ge1/x+1/2\ge1$.
 	
 	Since $p,\floor{q/2},\ceil{q/2}$ sum to
 	$\ell=3(m-1)+a$, Lemma~\ref{lem:balance} and
 	the estimates above give
 	\[
 	\begin{aligned}
 		aL_m+(3-a)L_{m-1}
 		\le L_p+L_{\floor{q/2}}+L_{\ceil{q/2}}
 		\le\frac1{1/2+1/x}+\frac1{7/4-1/x}.
 	\end{aligned}
 	\]
 	The last sum is a convex function of $1/x$ on
 	$[1/2,3/4]$ and equals $1+4/5=9/5$ at both
 	endpoints. It is therefore at most $9/5$
 	throughout the interval.
 \end{proof}

We now return to arbitrary $\ell>D\ge3$ and determine
when $\theta_p\le\theta_m$ for $m<p\le q=\ell-p$.

\begin{proposition}\label{prop:compare-splits}
	We have $\theta_p<\theta_m$ if and only if $p=m+1$ and
	\[
	(\ell,D)\in\{(6,4),(7,5),(8,3),(8,6),(14,3)\}.
	\]
	Equality $\theta_p=\theta_m$ holds if and only if
	$(\ell,D,p)$ is one of $(8,5,4),(8,6,4),(9,7,3)$.
\end{proposition}

\begin{proof}
	By Lemmas~\ref{lem:two-parts}, \ref{lem:degree-four}
	and~\ref{lem:binary-small}, it remains to show that
	$\theta_p>\theta_m$ when $D=3$ and $m\ge6$.
	Suppose $\theta_p\le\theta_m$. Recall that
	$s>2/3$ by Lemma~\ref{lem:threshold}.
	
	The balanced divisions of $m$ and $m-1$ into two
	parts share the part $\floor{m/2}$.
	Put $\alpha=H_{\floor{m/2}}$. By \eqref{eq:A},
	the corresponding pairs of $H_i$ are
	$(\alpha,t-\alpha)$ and $(s-\alpha,\alpha)$,
	both in nondecreasing order.
	Thus $s/2\le\alpha\le t/2$.
	Since all four parts lie between $2$ and $m-1$,
	\eqref{eq:H} gives
	\[
	2L_m+L_{m-1}
	=3f(\alpha)+2f(t-\alpha)+f(s-\alpha).
	\]
	
	Suppose first that $a\ge2$. Since $L_m\ge L_{m-1}$,
	Lemma~\ref{lem:second-division} gives
	$2L_m+L_{m-1}\le9/5$.
	By \eqref{eq:rt}, $t=1$, so $1/3<\alpha\le1/2$.
	Since $s>2/3$ and $f$ is strictly increasing,
	\[
	2L_m+L_{m-1}>
	3f(\alpha)+2f(1-\alpha)+f(2/3-\alpha).
	\]
	The right side is concave on $[1/3,1/2]$ and takes
	the values $9/5$ and $38/21$ at the endpoints.
	It is therefore at least $9/5$, a contradiction.
	
	Now suppose $a=1$. Lemma~\ref{lem:second-division}
	gives $L_m+2L_{m-1}\le9/5$ and $L_p\le1$.
	Since $p\ge m+2$ by Lemma~\ref{lem:binary-first},
	the monotonicity and discrete convexity of $(L_n)$ give
	$1\ge L_p\ge L_{m+2}\ge3L_m-2L_{m-1}.$
	Adding $L_m+2L_{m-1}\le9/5$ gives $L_m\le7/10$.
	Hence
	\[
	2L_m+L_{m-1}
	=\frac{3L_m+(L_m+2L_{m-1})}{2}
	\le\frac{39}{20}.
	\]
	
	On the other hand, $2/t+1/s=3$ by \eqref{eq:rt}.
	Since $s>2/3$, we have $t<4/3$ and hence
	$1/3<\alpha<2/3$.
	The mean of $(1-\alpha)/t$, $(1-\alpha)/t$ and
	$(1-\alpha)/s$ is $1-\alpha$. Thus the concavity
	of $f$ gives
	\[
	\begin{aligned}
		2f(t-\alpha)+f(s-\alpha)
		=3-\frac{2f((1-\alpha)/t)+f((1-\alpha)/s)}
		{1-\alpha}
		\ge3f(1-\alpha).
	\end{aligned}
	\]
	The function $f(\alpha)+f(1-\alpha)$ is strictly
	concave and takes the value $13/20$ at both $1/3$
	and $2/3$. Since $\alpha$ lies strictly between
	these two points, we obtain
	$2L_m+L_{m-1}
	\ge3\bigl(f(\alpha)+f(1-\alpha)\bigr)
	>\frac{39}{20},$
	a contradiction.
\end{proof}

\section{The extremal trees}\label{sec:all}

For $\ell\le D$, the star $\Ts=K_{1,\ell}$ is the unique
maximizer by~\cite{HH}. Suppose $\ell>D$ and write
$\ell=D(m-1)+a$ with $1\le a\le D$.

As shown in Section~\ref{sec:edge}, every $T\in\T(\ell,D)$
admits a split $p+q$ satisfying \eqref{eq:range}.
For any such split, \eqref{eq:min} and
Proposition~\ref{prop:edge} give
\[
\frac1{\lambda(\ell,D)}\le\theta_p\le\mu(T).
\]
If $T$ is extremal, both inequalities are equalities.
Thus $p$ attains the minimum in \eqref{eq:min} and $T$
minimizes $\mu$ among trees with this split.
If in addition $p>m$, then $q<\ell-m\le bm$, so
$\ceil{q/b}<p$ and Proposition~\ref{prop:edge}\textup{(ii)}
gives $T\cong\E(p,q)$.

\begin{proof}[\normalfont\bfseries Proof of Theorem~\ref{thm:main}]
	By Proposition~\ref{prop:compare-splits}, $\theta_p\ge\theta_m$
	for all $p>m$ except when $p=m+1$ and $(\ell,D)$ is
	one of the five pairs in the statement.
	Since $\theta_m=\mu(\Ts)$, \eqref{eq:min} shows that
	$\Ts$ is extremal outside these five cases.
	
	For each exceptional pair, $\theta_{m+1}<\theta_m$
	and all other $\theta_p$ are at least $\theta_m$.
	Thus every extremal tree has the split
	$(m+1)+(\ell-m-1)$ and is isomorphic to
	$\E(m+1,\ell-m-1)$ by
	Proposition~\ref{prop:edge}\textup{(ii)}.
\end{proof}

\begin{proof}[\normalfont\bfseries Proof of Theorem~\ref{thm:all}]
	By Theorem~\ref{thm:main}, we may exclude the five
	exceptional pairs. Then $1/\lambda(\ell,D)=\theta_m$.
	Let $T$ be extremal and choose a split $p+q$ satisfying
	\eqref{eq:range}. We have $\theta_p=\theta_m$.
	If~$p>m$, then $T\cong\E(p,q)$ as shown above, and
	Proposition~\ref{prop:compare-splits} leaves only
	$(\ell,D,p)=(8,5,4)$ and $(9,7,3)$.
	Since $q\le b$ in both cases, the corresponding trees
	are $S(4,4)$ and $S(3,6)$, respectively.
	Both are extremal and both pairs satisfy $2\le a<D$.

	Now suppose $p=m$. Then $q=b(m-1)+a-1$.
	If $a=1$, then $\ceil{q/b}=m-1$, so
	Proposition~\ref{prop:edge}\textup{(ii)} gives
	$T\cong\E(m,q)=\Ts$.
	If $a\ge2$, then $\ceil{q/b}=m$, so
	Proposition~\ref{prop:edge}\textup{(i)} gives
	$\theta_m=\rho_m$ and hence $\lambda(\ell,D)=1/\rho_m$.
	It also gives $\rho(R)\le\rho_m$ for every branch $R$
	at the endpoint of the splitting edge on the $q$ side.
	Conversely, suppose $a\ge2$ and every branch at some
	interior vertex $v$ of $T\in\T(\ell,D)$ has spectral
	radius at most $\rho_m$. By Lemma~\ref{lem:two},
	$\mu(T)\le\rho_m=\theta_m$, so $T$ is extremal.

	By Proposition~\ref{prop:branch} and Lemma~\ref{lem:convex},
	each branch at $v$ has at most $m$ leaves, and any
	with $m$ leaves is a copy of $\B(m)$.
	Neither of the two double stars above satisfies the
	branch condition, since at each of its interior vertices
	one branch has more than $m=2$ leaves.
	If $a=D$, then $\ell=Dm$, so all $D$ branches must be
	copies of $\B(m)$ and $T\cong\Ts$.

	Finally, suppose $2\le a<D$. We shall replace one of
	the $D-a$ copies of $\B(m-1)$ at the root of $\Ts$.
	In a separate copy of $\B(m)$, choose an internal vertex
	of greatest depth. It has at least two children, all
	of them leaves. Replace two of its pendant edges by
	a path of length two starting at that vertex.
	The resulting branch $R$ has $m-1$ leaves.

	At $z=\rho_m$, the two leaves contribute
	$2/(\rho_m-1)$ to the sum of the $H$-values at their
	parent. The new path contributes $1/(\rho_m-2)$, which
	is no larger since $\rho_m\ge\rho_2=3$.
	At each internal vertex strictly below the root of $\B(m)$,
	the original sum is less than one by Lemma~\ref{lem:rec}.
	If the sum does not increase, the branch rooted there
	still has spectral radius below $\rho_m$, and its
	$H$-value cannot increase by \eqref{eq:H}.
	Working back to the root gives $A_R(\rho_m)\le A_m(\rho_m)=1$,
	so $\rho(R)\le\rho_m$ by Lemma~\ref{lem:rec}.
	Replacing one copy of $\B(m-1)$ in $\Ts$ by $R$ therefore
	gives another extremal tree. It has a vertex of degree
	two, whereas $\Ts$ has none. Thus, apart from the five
	exceptions, the maximizer is unique precisely when $a=1$
	or $a=D$, that is, when $\ell\equiv0,1\pmod D$.
\end{proof}

For $\ell\le D$ the maximum is $1$.
In the three exceptional cases of Theorem~\ref{thm:main}
with $m=2$, we have $\ell-3=b$, so the extremal tree is
$S(3,\ell-3)$ and \eqref{eq:star} gives
$\lambda(\ell,D)=\ell/(4\ell-9)$.
For the other two exceptions, Lemma~\ref{lem:binary-small}
gives $\lambda(8,3)=1/5$ and
$\lambda(14,3)=7/(39+2\sqrt{193})$.

For all remaining pairs, $1/\lambda(\ell,D)=\theta_m$
by Theorem~\ref{thm:main}. If $a\ge2$, then
$\lambda(\ell,D)=1/\rho_m$ by Lemma~\ref{lem:split-comparison}.
If $a=1$, then $\ell-m=b(m-1)$, so
$A_{\ell-m}(z)=bH_{m-1}(z)$ by \eqref{eq:A}.
Hence Proposition~\ref{prop:edge}\textup{(ii)} gives
$1/\lambda(\ell,D)$ as the unique solution of
\[
 \frac1{A_m(z)}+\frac1{bH_{m-1}(z)}=1,
 \qquad \rho_{m-1}<z<\rho_m.
\]

\begin{proposition}\label{prop:asymptotic}
For all integers $\ell,D\ge3$,
\[
 2\sqrt6-7
 <\frac{\ell^2}{D^2}
  \left(\lambda(\ell,D)-\frac{D(D-2)}{(D-1)\ell}\right)
 \le\frac1{D-1}.
\]
Equality on the right holds precisely when $\ell=D$.
The lower bound is approached along a sequence with
$\ell/D\to\infty$. For each fixed $D$, the order
$\ell^{-2}$ of the error is best possible.
\end{proposition}

\begin{proof}
Put $x=\ell/D$ and $c=b/(b-1)$, so the main term is
$1/(cx)$. If $x\le1$, then $\lambda(\ell,D)=1$ and
$x^2-x/c\le x/b\le1/b$, with equality only at $x=1$.
If $x>1$, Wang and Wang~\cite[Theorem~1.1]{WW} give
$\lambda(\ell,D)\le(b-1)/(bx-1)$, so
$x^2(\lambda(\ell,D)-1/(cx))\le(b-1)x/(b(bx-1))<1/b$.
For $\ell=Db^h$ with $h\ge1$, the ball of radius $h+1$
attains their bound. Thus for fixed $D$, the normalized
error tends to $(b-1)/b^2>0$ as $h\to\infty$, so the
order $\ell^{-2}$ is best possible.

Each branch at the root of $\Ts$ is balanced and has
at most $m=\ceil{x}$ leaves. Hence
$\lambda(\ell,D)\ge\lambda_2(\Ts)\ge1/\rho_m$ by
Lemmas~\ref{lem:two} and~\ref{lem:convex}.
For the lower bound, put $e_n=\rho_n-cn$.
We shall prove that $e_n\le6-2\sqrt6$ for all $n\ge1$.

Let $g$ be a unit eigenvector of $\Gamma_{\B(n)}$
corresponding to $\rho_n$. The first edge contributes
$(\one^\top g)^2$ to $Q_{\B(n)}(g)=\rho_n$.
Each child branch contributes at most its spectral
radius times the sum of $g_r^2$ over its leaves.
For any set $L$ of leaves, since $\sum_r(g_r^2-1/n)=0$,
Cauchy--Schwarz gives
\[
 \begin{aligned}
 \sum_{r\in L}g_r^2-\frac{|L|}{n}
 \le\frac12\sum_r\left|g_r^2-\frac1n\right|\le\frac12
 \norm{g-\frac{\one}{\sqrt n}}
 \norm{g+\frac{\one}{\sqrt n}}
 =\sqrt{1-\frac{(\one^\top g)^2}{n}}.
 \end{aligned}
\]
Multiplying by $d\ge0$ and completing the square gives
\[
 (\one^\top g)^2+d\sum_{r\in L}g_r^2
 \le n+\frac{d|L|}{n}+\frac{d^2}{4n}.
\]

We first show that $e_n\le1-1/(b-1)$ for $n\le2b$.
For $n\le b$, this follows from $\rho_n\le n+1$.
For $b<n\le2b$, the child branches have one or two
leaves, with spectral radii $1$ and $3$, respectively.
Taking $d=2$ and $L$ to be the set of $2(n-b)$ leaves
in the two-leaf branches gives
$\rho_n\le n+1+(4(n-b)+1)/n$.
Since $4(b-1)(n-b)\le(n-1)^2$ and $b\le n$,
the last fraction is at most $(n-1)/(b-1)$, as required.

Now suppose $n>2b$ and write $n/b=k+t$, where
$k=\floor{n/b}$ and $0\le t<1$.
Of the $b$ child branches, $bt$ have $k+1$ leaves
and the rest have $k$. Let $L$ be the set of leaves
in branches of size $k+1$, so $|L|=bt(k+1)$.
Choose a child size $i$ for which $e_i$ is largest.
Since $\rho_j\le cj+e_i$ for each child size $j$,
taking $d=c$ gives
\[
 \rho_n
 \le(\one^\top g)^2+ck+e_i+c\sum_{r\in L}g_r^2
 \le n+ck+e_i+\frac{c|L|}{n}+\frac{c^2}{4n}.
\]
Using $cn=n+c(k+t)$ and $|L|-nt=bt(1-t)$, we obtain
\[
 n(e_n-e_i)
 \le cbt(1-t)+\frac{c^2}{4}
 \le bt(1-t)+\frac{3c}{4}\le b,
\]
where the last two inequalities follow from
$cb=b+c$, $t(1-t)\le1/4$ and $c\le2\le b$.

Since $i-1\le(n-1)/b$, we have
$e_n-e_i\le\frac bn
 <\frac b{n-1}\le\frac c{i-1}-\frac c{n-1}.$
We therefore prove by induction on $n>2b$ that
$e_n+c/(n-1)\le6-2\sqrt6$.
If $i>2b$, this follows from the induction hypothesis
since $i<n$. If $i\le2b$, as in the initial case
$n=2b+1$, then $e_i\le1-1/(b-1)$.
Using $n(e_n-e_i)\le bt(1-t)+3c/4$, together with
$k\ge2$ and $2c/(n-1)\le1/(b-1)$, we obtain
\[
 e_n+\frac c{n-1}
 \le e_i+\frac{t(1-t)}{k+t}+\frac{2c}{n-1}
 \le1+\frac{t(1-t)}{2+t}
 \le6-2\sqrt6.
\]
The last inequality follows from
$1+t(1-t)/(2+t)=6-(2+t)-6/(2+t)$.

Since $m<x+1$, we have $\rho_m<cx+c+6-2\sqrt6$.
Thus $\lambda(\ell,D)\ge1/\rho_m$ gives
$x^2(1/(cx)-\lambda(\ell,D))
<(c+6-2\sqrt6)/c^2<7-2\sqrt6$.

Equality in $1+t(1-t)/(2+t)\le6-2\sqrt6$ holds
when $t=\sqrt6-2$. To make $m/b$ close to $\sqrt6$
and $m-x$ close to $1$, take $m=\floor{\sqrt6\,b}$
and $\ell=D(m-1)+2$ and let $b\to\infty$.
For $b\ge3$, we have $2b<m<3b$.
Since $m\ge7$ and $a=2$, Theorem~\ref{thm:all}
gives $\lambda(\ell,D)=1/\rho_m$.

The child branches of $\B(m)$ have two or three
leaves, and exactly $m-2b$ of them have three.
For $j=2,3$, the ancestral matrix of $\B(j)$ is
$I_j+\one\one^\top$, with row sum $j+1$.
Taking the constant vector in the Rayleigh quotient gives
\[
 \rho_m\ge\frac{Q_{\B(m)}(\one)}m
 =m+3+\frac{3(m-2b)}m
 =m+6-\frac{6b}{m}.
\]
Thus $6-6b/m-m/(b-1)\le e_m\le6-2\sqrt6$.
Since $m/b\to\sqrt6$, we have $e_m\to6-2\sqrt6$.
Also $m-x=1-2/D$ and $c\to1$, so
$\rho_m-cx=e_m+c(m-x)\to7-2\sqrt6$
and $\rho_m/x\to1$. Therefore
\[
 x^2\left(\lambda(\ell,D)-\frac1{cx}\right)
 =-\frac{x}{c\rho_m}(\rho_m-cx)
 \longrightarrow2\sqrt6-7.
 \qedhere
\]
\end{proof}

We conclude with a finite construction based on
Theorem~\ref{thm:all}. In a branch with at least two leaves,
the \emph{initial path} runs from the attachment vertex to
the first vertex of degree at least three. The branches
beyond it have fewer leaves, so we can construct them first.

\begin{definition}\label{def:construct}
	Suppose the maximizer in $\T(\ell,D)$ is not unique.
	Start with a list of all paths of integer lengths
	$1\le h\le\rho_m$, each with one endpoint as its
	attachment vertex.

	For $n=2,\ldots,m-1$ in turn, take each multiset of
	listed branches $R_1,\ldots,R_k$ with $2\le k\le b$,
	$n$ leaves in total and $\rho(R_i)<\rho_m$ for every $i$.
	For each integer
	\[
	 1\le h\le\left(\sum_{i=1}^k H_{R_i}(\rho_m)\right)^{-1},
	\]
	identify the attachment vertices of $R_1,\ldots,R_k$
	with one end of a path of length $h$. List the resulting
	branch with the other end as its attachment vertex.
	Finally, add $\B(m)$ to the list.

	For each multiset of at most $D$ listed branches with
	$\ell$ leaves in total, identify their attachment vertices.
	Let $\mathcal C(\ell,D)$ consist of the trees so obtained,
	together with $S(4,4)$ if $(\ell,D)=(8,5)$ and $S(3,6)$
	if $(\ell,D)=(9,7)$.
\end{definition}

\begin{proposition}\label{prop:construct}
	The construction of $\mathcal C(\ell,D)$ gives every
	extremal tree in $\T(\ell,D)$ exactly once up to
	isomorphism.
\end{proposition}

\begin{proof}
	We first show that the list contains precisely the
	branches $R$ of maximum degree at most $D$ with
	$\rho(R)\le\rho_m$.
	A branch with one leaf is a path of length $h$, so
	$\Gamma_R=(h)$, $\rho(R)=h$ and
	$1/H_R(\rho_m)=\rho_m-h$ for $h<\rho_m$.

	Now suppose $R$ has at least two leaves. Let $h$ be the
	length of its initial path and $R_1,\ldots,R_k$ the
	branches beyond it.
	The first branching vertex has degree $k+1$, so $2\le k\le b$.
	Applying Lemma~\ref{lem:rec} along the path gives
	$\rho(R_i)<\rho(R)$ for every $i$, so we need only
	consider $\rho(R_i)<\rho_m$.
	If $\one^\top g=1$, each of the $h$ edges of the initial
	path contributes one to $Q_R(g)$. Thus \eqref{eq:joint}
	gives
	\[
	 \min_{\one^\top g=1}\bigl(\rho_m\norm{g}^2-Q_R(g)\bigr)
	 =\left(\sum_{i=1}^k H_{R_i}(\rho_m)\right)^{-1}-h.
	\]
	If $\rho(R)<\rho_m$, the minimum is $1/H_R(\rho_m)>0$
	by \eqref{eq:constrained}. If $\rho(R)=\rho_m$, the
	form is nonnegative and vanishes at a positive eigenvector
	of $\Gamma_R$ normalized to have sum one.
	If $\rho(R)>\rho_m$, such an eigenvector gives a negative
	value. Thus $\rho(R)\le\rho_m$ exactly when $h$ satisfies
	the bound in Definition~\ref{def:construct}. At the upper
	bound we have $\rho(R)=\rho_m$. For smaller $h$, we have
	$\rho(R)<\rho_m$, and subtracting $h$ from the upper bound
	gives $1/H_R(\rho_m)$ for the next step of the recursion.

	Since each $R_i$ has fewer leaves than $R$, induction
	on the number of leaves proves the claim for branches
	with fewer than $m$ leaves. By the proof of
	Theorem~\ref{thm:all}, adding $\B(m)$ completes the list.
	Each step allows only finitely many multisets and lengths.
	Each path is listed once. Every other branch determines
	its initial path and the multiset of branches beyond it,
	so it too is listed only once.

	Since $a\ge2$ and $D\ge3$, we have $\ell\ge3(m-1)+2>2m$.
	Thus at least three branches are needed to form a tree
	with $\ell$ leaves. Identifying their attachment vertices
	gives precisely the trees satisfying the branch condition
	in Theorem~\ref{thm:all}. As shown in its proof, neither
	of the two additional double stars can arise this way.

	It remains to check that distinct multisets give
	nonisomorphic trees. At the common attachment vertex $v$,
	each branch has at most $m<\ell/2$ leaves.
	At any other vertex, the component towards $v$ contains
	at least $\ell-m>\ell/2$ leaves. Hence $v$ is the unique
	leaf centroid, so the tree determines the multiset of
	branches at $v$.
\end{proof}

For example, let $D\ge4$ and $\ell=3D-1$. Then $m=3$,
$a=D-1$ and $\rho_3=4$ since $b\ge3$.
With at most three leaves per branch, we need $D-1$ copies
of $\B(3)$ and one branch with two leaves.

The two paths beyond the initial path of this last branch
must have lengths less than four. At $z=4$, paths of
lengths $1$, $2$ and $3$ have $H$-values $1/3$, $1/2$ and
$1$, respectively. By Definition~\ref{def:construct}, the
sum of the two $H$-values must be at most one, so neither
path can have length three. For each remaining pair the
sum lies in $[2/3,1]$, so the upper bound on the length
of the initial path lies in $[1,3/2]$. The initial path
therefore has length one, and the possible unordered
pairs of lengths are $(1,1)$, $(1,2)$ and $(2,2)$.
Hence $|\mathcal C(3D-1,D)|=3$, and each of these trees has
$\lambda_2=1/4$.

\section*{Disclosure statement}

The authors report no conflict of interest.

\section*{Data availability}

No datasets were generated or analysed during the current study.

\vspace{0.4cm}
\noindent{\bf Author Contributions Statement}

\vspace{0.2cm}
\noindent{ All authors contributed equally to the research and the writing of this manuscript. All authors read and approved the final version.}

\vspace{0.4cm}
\noindent{\bf Declaration on the use of AI}

\vspace{0.2cm}
\noindent{During the preparation of this manuscript, we used ChatGPT as a supplementary tool for proofreading and verifying proofs/calculations.}
The authors are responsible for all mathematical arguments and
for the final exposition.

\begingroup
\small
\pdfbookmark[1]{References}{references}

\endgroup
\end{document}